\documentclass[11pt]{article}

\usepackage{amsmath,amssymb,amsthm}
\usepackage[a4paper,margin=1in]{geometry}
\usepackage{booktabs}
\usepackage{enumitem}
\usepackage{microtype}
\usepackage[title,titletoc]{appendix}
\usepackage[hidelinks]{hyperref}

\newtheorem{theorem}{Theorem}[section]
\newtheorem{proposition}[theorem]{Proposition}
\newtheorem{lemma}[theorem]{Lemma}
\newtheorem{corollary}[theorem]{Corollary}
\newtheorem{conjecture}[theorem]{Conjecture}
\newtheorem*{theoremA}{Theorem A}
\newtheorem*{theoremB}{Theorem B}
\newtheorem*{theoremC}{Theorem C}
\theoremstyle{remark}
\newtheorem{remark}[theorem]{Remark}

\DeclareMathOperator{\diag}{diag}

\newcommand{\R}{\mathbb{R}}

\newcommand{\M}{\mathcal M}
\newcommand{\one}{\mathbf 1}
\newcommand{\ph}{\varphi}
\allowdisplaybreaks[1]
\hypersetup{pdftitle={Some Conjectures on the Converse Morley Problem in Non-Euclidean Geometry},pdfauthor={Quang Hung Tran}}

\newcommand{\Sph}{\mathbb S}
\newcommand{\Hyp}{\mathbb H}
\newcommand{\tr}{^{\mathsf T}}
\newcommand{\id}{\mathrm{id}}
\DeclareMathOperator{\Sym}{Sym}
\DeclareMathOperator{\arcosh}{arcosh}
\title{Some Conjectures on the Converse Morley Problem\\ in Non-Euclidean Geometry}
\author{Quang Hung Tran}
\date{}

\begin{document}
\maketitle

\begin{abstract}
The internal trisectors of the dihedral angles of a simplex determine one point for each facet. Suppose that these points form a regular simplex. Must the original simplex have a symmetry? In the three-sphere we give two examples with just one nonidentity symmetry, a half-turn in one case and a reflection in the other. On the spheres of dimensions four, five and six we give examples with all edge lengths distinct. In hyperbolic space we construct examples with exactly two reflecting hyperplanes in dimensions three, four and five. In dimension six our hyperbolic example has only one nonidentity symmetry, which interchanges three pairs of vertices simultaneously. We verify the examples by exact rational calculations. We also prove that in either geometry, in every dimension at least three, a simplex sufficiently close to a given regular simplex must itself be regular if its Morley simplex is regular.
\end{abstract}

\noindent\textit{Keywords.} Morley simplex, dihedral trisection, spherical geometry, hyperbolic geometry, reflection symmetry.

\tableofcontents

\section{Introduction}\label{intro}

Morley's theorem states that the adjacent internal angle trisectors of a Euclidean triangle determine an equilateral triangle. In a tetrahedron the six dihedral angles take the place of the three plane angles. At each edge of a given face one chooses the internal trisector nearest that face. The three chosen planes meet at a point, and the four points so obtained are the vertices of the Morley tetrahedron.

\pagebreak[3]
The Euclidean construction was studied in \cite{acta}. For a tetrahedron $ABCD$ with a regular Morley tetrahedron, \cite{tetra} asks whether, after relabelling, one always has
\begin{equation}\label{cross}
 AC=AD=BC=BD.
\end{equation}
This means that interchanging $A,B$ alone and interchanging $C,D$ alone are both symmetries. Each interchange is a reflection. In particular, their product is a half-turn. For Euclidean tetrahedra with a regular Morley tetrahedron, the existence of even one nonidentity symmetry implies \eqref{cross} after relabelling \cite{tetra}.

In higher dimensions the corresponding question is whether two reflections interchange disjoint pairs of vertices. In \cite{simplex} we conjectured this for Euclidean simplices in dimensions four and five. We also gave examples without reflecting hyperplanes in dimensions six through two hundred and in infinitely many higher dimensions. A simplex without a reflecting hyperplane may still have other symmetries.

We write $\M(T)$ for the Morley simplex and $\Sym(T)$ for the group of all ambient isometries carrying $T$ onto itself. A simplex is \emph{asymmetric} if $\Sym(T)=\{\id\}$. Spherical simplices lie in an open hemisphere and hyperbolic simplices have finite vertices. All simplices under consideration are nondegenerate. The curvatures are normalized to $+1$ and $-1$, respectively.

\begin{theoremA}[Spherical examples]\label{thA}
There are two tetrahedra in $\Sph^3$ whose Morley tetrahedra are regular of edge length $\arccos(6/7)$ and whose full symmetry groups are respectively
\[
 \{\id,(1\,2)(3\,4)\}
 \;\;\text{and}\;\;
 \{\id,(1\,2)\}.
\]
For each $n\in\{4,5,6\}$ there exists an asymmetric simplex $T\subset\Sph^n$ with regular $\M(T)$. All edges of $T$ have different lengths and all its interior dihedral angles are distinct.
\end{theoremA}

\begin{theoremB}[Hyperbolic examples]\label{thB}
For each $n\in\{3,4,5\}$ there is a compact nonregular simplex $T\subset\Hyp^n$ whose only hyperplane reflections induce $(1\,2)$ and $(3\,4)$. In $\Hyp^6$ there is a compact simplex $T$ with
\[
 \Sym(T)=\{\id,(1\,2)(3\,4)(5\,6)\}.
\]
In all four examples $\M(T)$ is regular of edge length $\arcosh(10001/10000)$.
\end{theoremB}

Neither spherical tetrahedron in Theorem~A satisfies \eqref{cross}, since that equality would give two reflections. The examples of Theorem~B have exactly two reflections in dimensions three through five and none in dimension six. Can one obtain any such example by moving the vertices of a fixed regular simplex arbitrarily little?

\begin{theoremC}\label{thC}
Let $n\ge3$ and let $T_0$ be a regular simplex in $\Sph^n$ or a compact regular simplex in $\Hyp^n$. There is a neighbourhood of $T_0$ in the space of labelled simplices such that, for every $T$ in this neighbourhood, regularity of $\M(T)$ implies regularity of $T$.
\end{theoremC}

Thus no sequence of nonregular simplices with regular Morley simplices can converge to a nondegenerate regular simplex. The common Morley edge length need not be fixed. We prove Theorem~C by differentiating the Gram matrix equation used to construct the examples in Theorems~A and~B.

\section{Dihedral trisection in the two geometries}\label{construction}

\subsection{Distances and convexity}

Put $m=n+1$. We recall the two standard models \cite{coxeter,ratcliffe}. On the sphere $\Sph_R^n=\{x\in\R^m:\|x\|=R\}$ of sectional curvature $R^{-2}$, the distance and the Euclidean chord are related by
\[
 d_{\Sph_R}(P,Q)=R\arccos\frac{P\cdot Q}{R^2},
 \;\;
 \|P-Q\|=2R\sin\frac{d_{\Sph_R}(P,Q)}{2R}.
\]
Since $0\le d_{\Sph_R}\le\pi R$, equality of spherical distances is equivalent to equality of Euclidean chord lengths in this embedding. We set $R=1$ and write $\Sph^n$ and $d_{\Sph}$.

In the hyperboloid model of curvature $-1$ we use the Lorentz form $\langle x,y\rangle_L=\sum_{i=1}^n x_i y_i-x_m y_m$. Then
\[
 \Hyp^n=\{x\in\R^m:\langle x,x\rangle_L=-1,\ x_m>0\},
 \;\;
 d_{\Hyp}(P,Q)=\arcosh(-\langle P,Q\rangle_L).
\]
The corresponding identity is
\[
 \langle P-Q,P-Q\rangle_L=4\sinh^2\!\bigl(d_{\Hyp}(P,Q)/2\bigr).
\]
In particular, our hyperbolic edge equalities refer to the intrinsic metric. The ordinary Euclidean norm of $P-Q$ in $\R^m$ is generally not invariant under a hyperbolic isometry.

Write $X$ for either space and $[x,y]=x\tr E y$ for the corresponding form, where $E=I$ or $E=\diag(1,\ldots,1,-1)$. For independent vertex vectors $A_1,\ldots,A_m\in X$, set
\[
 T=X\cap\left\{\sum_{i=1}^m t_i A_i:t_i\ge0\right\}.
\]
This is their geodesic convex hull. In the spherical case a linear functional taking value $1$ on each $A_i$ gives an open hemisphere containing $T$. Its edges are the shorter great-circle arcs. In the hyperbolic case every nonzero nonnegative combination of the $A_i$ is future timelike, by the triangle inequality on the first $n$ coordinates. Normalizing combinations with $\sum_i t_i=1$ shows compactness. In particular, there are no ideal vertices.

\subsection{The Morley vertices}

Let $F_i$ be the facet opposite $A_i$ and let $u_i$ be the inward unit normal to its linear span. Thus $[u_i,A_i]>0$ and $[u_i,A_j]=0$ for $j\ne i$. At an interior point of the ridge $F_i\cap F_j$, take a totally geodesic two-dimensional section orthogonal to the ridge. The angle of the resulting sector inside $T$ is the interior dihedral angle $\theta_{ij}\in(0,\pi)$. The two rays dividing the sector into three equal angles determine two totally geodesic hyperplanes through the ridge. We choose the one making angle $\theta_{ij}/3$ with $F_i$.

\begin{lemma}\label{vertex}
The $n$ trisectors chosen for $F_i$ meet in a unique point $v_i$ in the interior of $T$. It is characterized there by
\begin{equation}\label{ratio}
 \frac{[u_j,v_i]}{[u_i,v_i]}
 =\frac{\sin(2\theta_{ij}/3)}{\sin(\theta_{ij}/3)}
 =2\cos(\theta_{ij}/3)
 \;\;\text{for }j\ne i.
\end{equation}
\end{lemma}

\begin{proof}
Both normals are tangent to $X$ at a point of the ridge, so their span is positive definite in either model. In this plane the ratio of the two normal components of a ray at angle $\alpha$ from the first side is $\sin(\theta_{ij}-\alpha)/\sin\alpha$. It decreases strictly for $0<\alpha<\theta_{ij}$. Orthogonal projection onto the plane therefore gives \eqref{ratio} for the required trisector. For $x=\sum_j t_jA_j$ we have $[u_j,x]=t_j[u_j,A_j]$. Hence the ratios fix all positive $t_j$ up to a common factor. The resulting ray meets $X$ exactly once.
\end{proof}

We call the convex hull of $v_1,\ldots,v_m$ the \emph{Morley simplex} $\M(T)$. We call it \emph{regular} when the $v_i$ are linearly independent and all their pairwise intrinsic distances are equal. This convention excludes any degenerate configuration.

\subsection{Which symmetries are reflections?}

A vertex permutation preserving the intrinsic distances preserves the Gram matrix of the vertex basis. It extends uniquely to a linear isometry of the ambient form, which preserves the future sheet in the hyperbolic case. Conversely, an isometry preserving $T$ permutes its extreme points. Thus $\Sym(T)$ acts faithfully on its vertices.

A transposition acts as a reflection in a totally geodesic hyperplane. Indeed its negative eigenspace is spanned by the difference of the two vertex vectors, which has positive squared norm in either geometry. Conversely, a hyperplane reflection is an involution with a one-dimensional negative eigenspace. In a permutation basis the dimension of this eigenspace is the number of disjoint transpositions in the involution. In particular a product of three disjoint transpositions cannot be a hyperplane reflection.

\section{Conjectures on symmetry}\label{conj}

\subsection{Positive curvature}

\begin{conjecture}[Spherical tetrahedra]\label{spherical3}
Let $T$ be a convex spherical tetrahedron in $\Sph^3$. If $\M(T)$ is regular with respect to $d_{\Sph}$, then $\Sym(T)\ne\{\id\}$.
\end{conjecture}

For a tetrahedron this conclusion means that there is a reflection or a half-turn, possibly both. Indeed a $4$-cycle squares to a double transposition. A $3$-cycle forces its three vertices to form an equilateral face equidistant from the fourth vertex, so that any two of the three can be interchanged. A double transposition fixes the great circle in the span of the two pair sums and acts as a half-turn about it. The first part of Theorem~A shows why one cannot prescribe which of the two types must occur.

\begin{conjecture}[Asymmetric spherical simplices]\label{spherical}
For every integer $n\ge4$ there exists a convex spherical $n$-simplex $T\subset\Sph^n$ such that $\Sym(T)=\{\id\}$ and $\M(T)$ is regular with respect to $d_{\Sph}$.
\end{conjecture}

Theorem~A establishes Conjecture~\ref{spherical} for $n=4,5,6$. It remains to prove the existence of such a simplex for every $n\ge7$.

\subsection{Negative curvature}

\begin{conjecture}[Hyperbolic Morley conjecture]\label{hyp}
Let $n\in\{3,4,5\}$ and let $T=A_1\cdots A_{n+1}$ be a compact hyperbolic $n$-simplex in $\Hyp^n$. If $\M(T)$ is regular with respect to $d_{\Hyp}$, then, after a relabelling, $T$ admits two hyperplane reflections inducing the disjoint transpositions $(1\,2)$ and $(3\,4)$. Equivalently, writing $d_{ij}=d_{\Hyp}(A_i,A_j)$, we have
\begin{equation}\label{twoswaps}
 \begin{aligned}
 d_{1j}&=d_{2j} &&(j\notin\{1,2\}),\\
 d_{3j}&=d_{4j} &&(j\notin\{3,4\}).
 \end{aligned}
\end{equation}
\end{conjecture}

For $n=3$ this says precisely that the vertices may be labelled $A,B,C,D$ so that
\[
 d_{\Hyp}(A,C)=d_{\Hyp}(A,D)=d_{\Hyp}(B,C)=d_{\Hyp}(B,D).
\]
For $n=4$ or $5$, each additional vertex must also be equidistant from $A,B$ and equidistant from $C,D$. The condition does not equate these two distances. Theorem~B shows that a third reflection cannot be required in any of the three dimensions.

\begin{conjecture}[Asymmetric hyperbolic simplices]\label{hyperasym}
For every integer $n\ge6$ there exists a compact hyperbolic $n$-simplex $T\subset\Hyp^n$ such that $\Sym(T)=\{\id\}$ and $\M(T)$ is regular with respect to $d_{\Hyp}$.
\end{conjecture}

The two existence conjectures require one example in each indicated dimension. No common length is prescribed. In particular, the six-dimensional case of Conjecture~\ref{hyperasym} remains open in this paper. The last example of Theorem~B disproves the extension of Conjecture~\ref{hyp} to $n=6$ but still has a symmetry of order two.

\section{A common Gram matrix criterion}\label{gram}

Let $U$ and $V$ have columns $u_i$ and $v_i$, respectively. Write $J=\one\one\tr$, where $\one\in\R^m$ is the vector of ones, and put
\[
 k_{ii}=1,\;\;
 k_{ij}=2\cos(\theta_{ij}/3)\ (i\ne j),\;\;
 K=(k_{ij}),\;\;
 \ph(z)=\frac{3z-z^3}{2}.
\]
The Gram matrix $H=U\tr E U$ is $\ph[K]$, where the brackets indicate entrywise application. Indeed $[u_i,u_j]=-\cos\theta_{ij}$ for $i\ne j$, and $\ph(1)=1$. The function $\ph$ decreases strictly from $1$ to $-1$ on $[1,2]$.

For a proposed common edge length $\ell$ of $\M(T)$ set
\[
\begin{array}{ccl}
 X=\Sph^n & q=\cos\ell, & -1/n<q<1,\\
 X=\Hyp^n & q=\cosh\ell, & 1<q.
\end{array}
\]
These are exactly the ranges for a nondegenerate regular simplex, as can be seen from the eigenvalues of its Gram matrix. Put
\[
 a=\sqrt{|1-q|},\;\;
 r=\frac{q}{1+nq},\;\; B=I-rJ.
\]
In either model the desired Gram matrix $G=V\tr E V$ has inverse $B/a^2$. In fact
\begin{equation}\label{G}
 G=
 \begin{cases}
 (1-q)I+qJ & \text{on the sphere},\\
 (q-1)I-qJ & \text{on the hyperboloid}.
 \end{cases}
\end{equation}
Its eigenvalues are $a^2$ on $\one^\perp$ and $1+nq$ or $-(1+nq)$ on the line of $\one$, respectively.

\begin{proposition}[Realization criterion]\label{realization}
Suppose $K$ is symmetric with diagonal $1$ and $1<k_{ij}<2$ for $i\ne j$. There exists a simplex $T$ with this matrix $K$ and a regular Morley simplex of edge length $\ell$ if and only if $K$ is invertible and, for some positive diagonal matrix $D$,
\begin{equation}\label{system}
 H=\ph[K]=KDBDK,
\end{equation}
with the additional requirement in the hyperbolic case that every entry of $H^{-1}$ be strictly negative. In either case $\Sym(T)$ is the group of simultaneous row and column permutations preserving $K$.
\end{proposition}

\begin{proof}
If such a simplex exists, Lemma~\ref{vertex} gives $U\tr E V=aKD$, with $D=\diag(d_1,\ldots,d_m)$ and $d_i=[u_i,v_i]/a>0$. Both $U$ and $V$ are invertible, so $K$ is invertible. Inserting $VG^{-1}V\tr=E$ into $U\tr E U$ gives \eqref{system}. The columns of $W=E(U\tr)^{-1}$ are the dual basis of the normals and are positive multiples of the corresponding vertices. Since $W\tr E W=H^{-1}$, the required sign follows in the hyperbolic case.

Conversely, choose $V$ with Gram matrix \eqref{G}, which is possible by its signature. In the hyperbolic case the unit timelike columns are on the same sheet because their mutual products are $-q<-1$. Choose the future sheet. Define
\[
 U=a E(V\tr)^{-1}DK,\;\; W=E(U\tr)^{-1}.
\]
Then $U\tr E U=H$ and $U\tr E V=aKD$. Thus the columns of $U$ are unit normals and $V=W(aKD)$. In the spherical case normalize each column of $W$ to unit length. In the hyperbolic case the sign of $H^{-1}$ makes these columns timelike and puts them in one time cone. They are future-pointing since each column of $V$ is a positive combination of them. Normalize them to Lorentz square $-1$. In either case the normalized columns give the required vertices $A_i$ with $u_i$ as inward normals. The columns of $V$ are interior points. By the triple-angle identity and $1<k_{ij}<2$ the angles recover the prescribed $k_{ij}$, so Lemma~\ref{vertex} identifies these points with the Morley vertices.

Finally, a symmetry preserves the inward normal Gram matrix. A permutation preserving $H$ preserves $H^{-1}$ and therefore the Gram matrix of the normalized dual basis. It is a symmetry of $T$. Since $\ph$ is injective on $(1,2)$, the same permutations preserve $K$.
\end{proof}

\begin{remark}\label{distances}
Set $P=H^{-1}$. The normalized dual basis gives the original lengths directly from the dihedral data. For $i\ne j$,
\[
 \frac{P_{ij}}{\sqrt{P_{ii}P_{jj}}}
 =
 \begin{cases}
 \cos d_{\Sph}(A_i,A_j) & (X=\Sph^n),\\
 -\cosh d_{\Hyp}(A_i,A_j) & (X=\Hyp^n).
 \end{cases}
\]
The sign condition in Proposition~\ref{realization} excludes hyperbolic solutions with ideal or nonfinite vertices.
\end{remark}

\section{Simplices close to a regular simplex}\label{local}

\begin{proof}[Proof of Theorem C]
At a regular simplex all off-diagonal entries of $K$ equal a number $z\in(1,2)$. Write
\[
 K=zJ-hI,\;\; h=z-1,\;\; t=1+nz,\;\; e=mr-1.
\]
The eigenvalues of $K$ are $-h$ and $t$, so $K$ is invertible. By Lemma~\ref{vertex}, $U\tr E V$ is $K$ times an invertible diagonal matrix. Thus the Morley vertices are independent. All their distances are equal by permutation symmetry, and $D=dI$ in \eqref{system}.

Now $BK=bJ-hI$, where $b=(h-et)/m$. Restricting \eqref{system} to $\one^\perp$ and to the line of $\one$ gives
\begin{equation}\label{reg}
 d^2=\frac{1-\ph(z)}{h^2}=\frac{z+2}{2},
 \;\; 1+n\ph(z)=-ed^2t^2 .
\end{equation}
We claim that $b>9h/(10m)$. On the sphere $e=(q-1)/(1+nq)<0$, so $b>h/m$. In hyperbolic space every $n$ of the normals lie in the positive definite tangent space at their common vertex. Hence $1+(n-1)\ph(z)>0$, whereas $1+n\ph(z)<0$ by \eqref{reg}. In particular $z>\sqrt3>5/3$. It follows that $h>2/3$, $d^2>11/6$, $t>6$, and
\[
 0<et<\frac{1}{(n-1)d^2t}<\frac1{22}<\frac h{10}.
\]
This proves the claim for $n\ge3$.

Keep $q$ fixed. Linearize the right side of \eqref{system} minus the left, writing $X=\delta K$ with $X\tr=X$ and $X_{ii}=0$, and $\delta D=d\,\diag(y_1,\ldots,y_m)$. Put $s_i=\sum_jX_{ij}$ and $Y=\sum_i y_i$. With $L_y=\diag(y_1,\ldots,y_m)$ the differential of $KDBDK$, divided by $d^2$, is
\[
 XBK+KBX+KL_y BK+KB L_y K.
\]
Using $-2h-\ph'(z)/d^2=h^2/(z+2)$ for the off-diagonal coefficient, the kernel equations become
\begin{equation}\label{linear}
 \frac{h^2 X_{ij}}{z+2}+b(s_i+s_j)+2h^2\delta_{ij}y_i
 -h(z+b)(y_i+y_j)+2zbY=0 ,
\end{equation}
where $\delta_{ij}$ is the Kronecker delta. On the diagonal this gives
\begin{equation}\label{diag}
 b s_i-h(1+b)y_i+zbY=0.
\end{equation}
Subtracting the two equations \eqref{diag} at $i,j$ from \eqref{linear} for $i\ne j$ yields $X_{ij}=(z+2)(y_i+y_j)$. Summing along row $i$ and substituting back into \eqref{diag} gives
\[
 Cy_i+(2z+2)bY=0,\;\;
 C=b\bigl((m-2)(z+2)-h\bigr)-h.
\]
Since $m\ge4$ and $1<z<2$, we have
\[
 \frac{C}{h}>\frac{9(3m-7)}{10m}-1>0 .
\]
Summing over $i$ gives $Y=0$, hence every $y_i$ and every $X_{ij}$ vanishes. The Jacobian is square, with $m(m+1)/2$ variables and equations, so it is invertible.

The implicit function theorem now gives a unique nearby solution $(K,D)$ for each nearby $q$. Intersect the neighbourhood with its finitely many images under permutations. By uniqueness the solution is fixed by every permutation. Hence $T$ is regular by Proposition~\ref{realization}. The data of a nearby simplex with regular $\M(T)$ vary continuously by the dual basis construction in Lemma~\ref{vertex}, so this proves the stated neighbourhood assertion.
\end{proof}

\section{Proofs of Theorems A and B}\label{proofs}

Table~\ref{cases} lists the examples used in Theorems~A and~B. The subscripts indicate the dimension. We use $q=\cos\ell$ in the spherical rows and $q=\cosh\ell$ in the hyperbolic rows. In the last column a list of transpositions gives \emph{all} the reflections. A simultaneous interchange is written as a product.

\begin{table}[ht]
\centering
\caption{Symmetries of $T$ when $\M(T)$ is regular.}
\label{cases}
\begin{tabular}{@{}llcl@{}}
\toprule
Case & $q$ & $|\Sym(T)|$ & Symmetries of $T$\\
\midrule
$S_{3a}$ & $6/7$ & 2 & Only nonidentity element $(1\,2)(3\,4)$\\
$S_{3b}$ & $6/7$ & 2 & Only nonidentity element $(1\,2)$\\
$S_4$ & $15/23$ & 1 & Asymmetric\\
$S_5$ & $4/5$ & 1 & Asymmetric\\
$S_6$ & $14/15$ & 1 & Asymmetric\\
\midrule
$H_3$ & $10001/10000$ & 4 & Reflections $(1\,2)$, $(3\,4)$\\
$H_4$ & $10001/10000$ & 8 & Reflections $(1\,2)$, $(3\,4)$\\
$H_5$ & $10001/10000$ & 8 & Reflections $(1\,2)$, $(3\,4)$\\
$H_6$ & $10001/10000$ & 2 & Only nonidentity element $(1\,2)(3\,4)(5\,6)$\\
\bottomrule
\end{tabular}
\end{table}

\subsection{Existence of the nine simplices}

List the entries $k_{ij}$ for $i<j$ in lexicographic order, followed by $d_1,\ldots,d_m$, to obtain a vector $x$. Let $F(x)$ list the upper triangle, including the diagonal, of $KDBDK-\ph[K]$ in row order. All computations use the full system, without imposing symmetry. For each row of Table~\ref{cases} the appendix gives a rational centre $x_0$. Use the maximum norm on vectors and the maximum absolute row sum norm on matrices. Write $K_0=K(x_0)$, $H_0=\ph[K_0]$, $P_0=H_0^{-1}$ and $L=F'(x_0)$.

\begin{lemma}\label{bounds}
At every centre we have
\begin{equation}\label{numerics}
 \|L^{-1}\|_\infty<5000,\;\;
 \|L^{-1}F(x_0)\|_\infty<10^{-12},\;\;
 \|K_0^{-1}\|_\infty<20.
\end{equation}
For the four hyperbolic centres, $\|P_0\|_\infty<630$ and $\max_{ij}(P_0)_{ij}<-1$. For $S_4,S_5,S_6$, we have $\|P_0\|_\infty<320$ and $\min_i(P_0)_{ii}>1$.
\end{lemma}

\begin{proof}
Put $W=KD$ and $w_i=\sum_j W_{ij}$. The residual at position $ij$ is
\[
 \sum_a W_{ia}W_{ja}-r w_i w_j-\ph(k_{ij}).
\]
For each coordinate vector $e_j$ compute column $j$ of $L$ by
\[
 \frac{F(x_0-2e_j)-8F(x_0-e_j)+8F(x_0+e_j)-F(x_0+2e_j)}{12}.
\]
This identity is exact on polynomials of degree at most four, as is seen by expanding the four terms. We apply Gaussian elimination over the rationals to $[L\mid I\mid F(x_0)]$, $[K_0\mid I]$ and $[H_0\mid I]$. The last column of the first reduced matrix is $L^{-1}F(x_0)$. Taking absolute row sums in each inverse gives the bounds in Appendix~\ref{data}. Comparing the entries of $P_0$ with $-1$ in the hyperbolic cases and its diagonal with $1$ in the three asymmetric spherical cases gives the remaining inequalities.
\end{proof}

Set $\rho=10^{-11}$ and consider the closed box $\|x-x_0\|_\infty\le\rho$. Throughout each box, $1<k_{ij}<2$ for $i\ne j$ and $0<d_i<2$. Every component of $F$ has sum of absolute second partial derivatives bounded by
\begin{equation}\label{hessian}
 48(m+m^2r)+6<700 .
\end{equation}
Indeed the first sum in the residual has $m$ products of four factors, and the second has $m^2$ products with coefficient $-r$. Differentiation twice selects at most twelve ordered pairs of factors, leaving a product of magnitude at most four. This bound also covers repeated variables. The cubic contributes at most six. In these nine cases $0<r<1/n$ and the last inequality in \eqref{hessian} follows by inserting the corresponding $m$ and $q$ from Table~\ref{cases}.

Consider $N(x)=x-L^{-1}F(x)$. By Lemma~\ref{bounds} and \eqref{hessian},
\[
 \|N'(x)\|_\infty\le5000\cdot700\rho<10^{-4},
 \;\; \|N(x_0)-x_0\|_\infty<10^{-12}.
\]
As $10^{-12}+10^{-4}\rho<\rho$, this is a contraction of the box into itself. Its unique fixed point $x_*$ solves \eqref{system}. Moreover, $\|K_0^{-1}(K-K_0)\|_\infty<20n\rho<1$, so $K$ is invertible throughout the box.

\subsection{Finite vertices and distinct edge lengths}

Put $H=\ph[K(x_*)]$ and $P=H^{-1}$. Since $|\ph'|\le9/2$ on $[1,2]$ and $n\le6$, we have $\|H-H_0\|_\infty\le27\rho$. For any bound $\|P_0\|_\infty<M$ with $27M\rho<1$, the Neumann series gives
\begin{equation}\label{perturb}
 \|P-P_0\|_\infty\le\varepsilon_M
 =\frac{27M^2\rho}{1-27M\rho}.
\end{equation}
In all four hyperbolic cases $\varepsilon_{630}<1/100$. Thus $P$ is entrywise negative. Proposition~\ref{realization} now realizes all nine solutions as simplices of the stated type.

In $S_4,S_5,S_6$ we also check distinctness of the original edge lengths. Write $p_{ij}=(P_0)_{ij}$ and $c_{ij}=p_{ij}/\sqrt{p_{ii}p_{jj}}$. For $i<j$ the $c_{ij}$ lie in $(-1,1)$ and their pairwise differences in absolute value exceed $10^{-3}$. Here is a rational check. For each pair form the signed integer
\[
 \operatorname{sgn}(p_{ij})
 \left\lfloor\sqrt{\left\lfloor
 10^{16}\frac{p_{ij}^2}{p_{ii}p_{jj}}\right\rfloor}\right\rfloor .
\]
The absolute differences between these integers exceed $100002$ in each of the three columns of spherical data. Division by $10^8$ approximates each $c_{ij}$ within $10^{-8}$.

By \eqref{perturb}, $\varepsilon=\varepsilon_{320}<3\cdot10^{-5}$. Since $p_{ii}>1$, the ratio of the new normalizing denominator to the old one lies between $1-\varepsilon$ and $1+\varepsilon$. Consequently each normalized entry changes by at most $2\varepsilon/(1-\varepsilon)<10^{-4}$. By Remark~\ref{distances} all edge lengths remain distinct at the exact solution.

\subsection{Determining the full symmetry group}

For each centre the distinct off-diagonal labels of $K_0$ differ by more than $2\rho$. Hence a permutation preserving $K(x_*)$ must preserve $K_0$. Conversely, every permutation preserving $K_0$ also preserves $D_0$ in our data. It sends the box to itself and takes solutions to solutions. Uniqueness forces it to preserve the exact solution. Thus the symmetry calculation reduces to comparing integers.

For example, the pattern of $K_0$ in case $H_6$ is
\[
 \begin{pmatrix}
 1&a&b&c&d&e&f\\
 a&1&c&b&e&d&f\\
 b&c&1&g&h&i&j\\
 c&b&g&1&i&h&j\\
 d&e&h&i&1&k&l\\
 e&d&i&h&k&1&l\\
 f&f&j&j&l&l&1
 \end{pmatrix},
\]
where different letters denote different numbers. Each of $a,g,k$ occurs on a single unordered pair. Thus the three pairs are preserved individually and vertex $7$ is fixed. As $b\ne c$ and $d\ne e$, the choice of whether to interchange the first pair determines the choices for the other two. Simultaneously interchanging all three works.

For $S_4,S_5,S_6$ the entries above the diagonal are pairwise distinct. Thus the dihedral angles are distinct and every symmetry fixes each unordered pair of vertices. In the three tetrahedral examples the labels on $12$ and $34$ each occur once. The other four labels allow only the simultaneous swap in $S_{3a}$, only $(1\,2)$ in $S_{3b}$, and both swaps independently in $H_3$.

In $H_4$ and $H_5$ the smallest label occurs precisely on $12$ and $34$. Each pair can be swapped internally. The two pairs can also be exchanged, fixing $5$ in $H_4$ and interchanging $5,6$ in $H_5$. In $H_5$ the labels on $15$ and $16$ differ, so the action on the first four vertices determines that on the last two. This gives eight permutations in either case, of which only $(1\,2)$ and $(3\,4)$ are reflections. This proves Theorems~A and~B.

\begin{corollary}\label{families}
Each row of Table~\ref{cases} belongs to a family of pairwise noncongruent simplices with the same symmetry group, parametrized by the common Morley edge length in an open interval.
\end{corollary}
\begin{proof}
The bound on $N'(x_*)$ implies invertibility of $F'(x_*)$. The implicit function theorem gives a local branch as $q$ varies. Strict inequalities persist, and local uniqueness preserves all the symmetries of the initial solution. Distinct labels stay separated, excluding additional symmetries. An isometry of the original simplices would carry their Morley simplices to one another, so distinct values of $q$ give noncongruent simplices.
\end{proof}

\section{Concluding remarks}\label{conclusion}

The sign of the curvature enters the Gram criterion through the line spanned by $\one$. The eigenvalue of $B$ on this line is $(1-q)/(1+nq)$. It is positive on the sphere and negative on the hyperboloid. In the latter case the inverse normal Gram matrix must also satisfy the sign condition that makes every vertex finite. As $q$ tends to $1$ from either side, $B$ tends to $I-J/(n+1)$, the orthogonal projection onto $\one^\perp$. This is the algebraic limit corresponding to a fixed intrinsic length as the radius of curvature tends to infinity.

In $\Sph^4$ all ten edges of $T$ can have different lengths. In $\Hyp^3,\Hyp^4$ and $\Hyp^5$ our examples show that a third reflection cannot be required. Whether two reflections must always exist in these dimensions remains open here. In $\Hyp^6$ the question is whether $T$ can be asymmetric. By Corollary~\ref{families}, varying the Morley edge length in the family through $H_6$ preserves the simultaneous interchange of three pairs.

\clearpage
\begin{appendices}
\section{Rational data for the examples}\label{data}

For each column divide the listed integers by $10^{14}$ to obtain the centre of the box of radius $10^{-11}$. Use $q$ from Table~\ref{cases}. Read the strict upper triangle of $K_0$ row by row, followed by the diagonal of $D_0$. Thus for $n=3$ the order is
\[
 k_{12},k_{13},k_{14},k_{23},k_{24},k_{34},d_1,d_2,d_3,d_4.
\]

\begin{center}
\small\setlength{\tabcolsep}{3.2pt}
\begin{tabular}{@{}rrrrrr@{}}
\toprule
Index & $S_{3a}$ & $S_{3b}$ & $H_{3}$ & $H_{4}$ & $H_{5}$\\
\midrule
1 & 135869176187389 & 145997639410884 & 164889058086665 & 162632883289638 & 165109922708821\\
2 & 154734514947412 & 159486214364772 & 184504392994280 & 180505187537580 & 180072717540224\\
3 & 132718074389138 & 128226954692255 & 184504392994280 & 180505187537580 & 180072717540224\\
4 & 132718074389138 & 159486214364772 & 184504392994280 & 186733821623620 & 177465936784912\\
5 & 154734514947412 & 128226954692255 & 184504392994280 & 180505187537580 & 183555450374418\\
6 & 170645758330047 & 152565661403876 & 189270090262319 & 180505187537580 & 180072717540224\\
7 & 100916275141116 & 131529015698226 & 135072028578582 & 186733821623620 & 180072717540224\\
8 & 100916275141116 & 131529015698226 & 135072028578582 & 162632883289638 & 177465936784912\\
9 & 132450663373808 & 131770355359842 & 139511664433896 & 186733821623620 & 183555450374418\\
10 & 132450663373808 & 95519735998611 & 139511664433896 & 186733821623620 & 165109922708821\\
11 &  &  &  & 134653793724803 & 183555450374418\\
12 &  &  &  & 134653793724803 & 177465936784912\\
13 &  &  &  & 134653793724803 & 183555450374418\\
14 &  &  &  & 134653793724803 & 177465936784912\\
15 &  &  &  & 139611447013064 & 186382447623889\\
16 &  &  &  &  & 135112901439652\\
17 &  &  &  &  & 135112901439652\\
18 &  &  &  &  & 135112901439652\\
19 &  &  &  &  & 135112901439652\\
20 &  &  &  &  & 138339005264522\\
21 &  &  &  &  & 138339005264522\\
\bottomrule
\end{tabular}
\end{center}

The following table gives strict upper bounds for the calculations in Lemma~\ref{bounds}. We write $\beta=\|L^{-1}F(x_0)\|_\infty$. All bounds are obtained by rounding up after rational elimination.
\begin{center}
\small
\setlength{\tabcolsep}{4pt}
\begin{tabular}{@{}lrrrrrrrrr@{}}
\toprule
 & $S_{3a}$ & $S_{3b}$ & $S_4$ & $S_5$ & $S_6$ & $H_3$ & $H_4$ & $H_5$ & $H_6$\\
\midrule
$\|L^{-1}\|_\infty$ & 39 & 84 & 4814 & 338 & 131 & 15 & 23 & 36 & 97\\
$10^{15}\beta$ & 5 & 5 & 5 & 5 & 5 & 4 & 5 & 5 & 5\\
$\|K_0^{-1}\|_\infty$ & 5 & 7 & 20 & 9 & 5 & 3 & 3 & 3 & 4\\
$\|P_0\|_\infty$ & 18 & 39 & 320 & 44 & 14 & 629 & 629 & 447 & 621\\
\bottomrule
\end{tabular}
\end{center}
For instance, $S_4$ gives the largest inverse Jacobian norm. Its bound $4814$ still gives $4814\cdot700\cdot10^{-11}<10^{-4}$ in the contraction estimate.

\newpage
\noindent The last four columns give the centres for $S_4,S_5,S_6$ and $H_6$ in units of $10^{-14}$.

\begin{center}
\small
\begin{tabular}{@{}rrrrr@{}}
\toprule
Index & $S_{4}$ & $S_{5}$ & $S_{6}$ & $H_{6}$\\
\midrule
1 & 109345127259497 & 130153858324345 & 141733853794578 & 175168082012716\\
2 & 112989595614748 & 152873878166987 & 173703780222962 & 166192671221995\\
3 & 120990785679308 & 140351568278572 & 164149806003826 & 156783634989895\\
4 & 116022561805538 & 125901474635306 & 153868561857262 & 161097954584322\\
5 & 116151991655645 & 126593966200654 & 155042414542626 & 181323456286101\\
6 & 117720409071401 & 143006846084866 & 146029951582118 & 185699958000082\\
7 & 109403592773789 & 121973422585940 & 169190438772824 & 156783634989895\\
8 & 124267378981794 & 121663461573718 & 153061068145094 & 166192671221995\\
9 & 121259391857701 & 141927703614335 & 136364223102909 & 181323456286101\\
10 & 118846976028853 & 138046393095106 & 140776941919119 & 161097954584322\\
11 & 112226926426764 & 150875512495432 & 154928028447143 & 185699958000082\\
12 & 89246847058759 & 158251040655322 & 163438879327514 & 152056281680755\\
13 & 124520308007645 & 135180601813918 & 165407214725376 & 175392566113178\\
14 & 124660920038555 & 149078329507439 & 175774438083085 & 169044343081238\\
15 & 121912491513911 & 139713034857119 & 176298496142150 & 186215350637331\\
16 &  & 109412575449019 & 142039108868787 & 169044343081238\\
17 &  & 101031969180106 & 164253214789568 & 175392566113178\\
18 &  & 128213790613369 & 170020702680202 & 186215350637331\\
19 &  & 116891107688740 & 152730761900329 & 185644654277221\\
20 &  & 121304852467807 & 162877888970878 & 186462145068319\\
21 &  & 127860447662386 & 164854372883826 & 186462145068319\\
22 &  &  & 125804656947790 & 131055888934592\\
23 &  &  & 114326191065906 & 131055888934592\\
24 &  &  & 133951401626624 & 129501158201605\\
25 &  &  & 129047825015279 & 129501158201605\\
26 &  &  & 121414427899282 & 135026708313956\\
27 &  &  & 133433968927871 & 135026708313956\\
28 &  &  & 132241455384354 & 138071088942307\\
\bottomrule
\end{tabular}
\end{center}

\end{appendices}

\paragraph{Acknowledgements.}
ChatGPT assisted in finding the examples, developing the proofs, writing the verification code and preparing the text. The author has checked the entire manuscript and takes full responsibility for its mathematical content.

\medskip
\noindent{\small\itshape High School for Gifted Students, VNU University of Science, Hanoi, Vietnam\par}
\end{document}